\documentclass[11pt]{article}

\usepackage{amsmath,amssymb,amsthm}
\usepackage{geometry}
\newtheorem{theorem}{Theorem}[section]
\newtheorem{lemma}[theorem]{Lemma}

\theoremstyle{definition}
\newtheorem{definition}[theorem]{Definition}

\title{Finite groups with $p$-nilpotent second maximal subgroup\footnote{Corresponding author: W. Meng (mlwhappyhappy@163.com).
W. Meng is supported by National Natural Science Foundation of China (12661001), Guangxi Natural Science
				Foundation Program (2026GXNSFAA00641090) and Guangxi Colleges and Universities Key Laboratory of Data Analysis and Computation.
}}
\author{Wei Meng, Zhennan Hu\\
School of Mathematics and Computing Science,\\
 Guilin University of Electronic Technology,\\
 Guilin, Guangxi, 541002, P.R. China.\\
   Emails: mlwhappyhappy@163.com, 2911038260@qq.com}

\date{}

\begin{document}

\maketitle

\begin{abstract}

Let $G$ be a finite group and $\pi(G)$ denote the set of primes dividing $|G|$. In this paper,  $G$ is said to be an $\mathcal{SM}_p$-group if $G$ is non-$p$-nilpotent, but every second maximal subgroup of $G$ is  $p$-nilpotent for some $p\in\pi(G)$.  We prove that each solvable $\mathcal{SM}_p$-group has precisely two or three distinct prime divisors, and we give a full structural classification for solvable $\mathcal{SM}_p$-groups by distinguishing the cases $\pi(G)=\{p,q\}$ and $\pi(G)=\{p,q,r\}$. In the non-solvable setting, we show that any non-solvable $\mathcal{SM}_p$-group is not $p$-closed. Motivated by existing results for $p=2$, we also classify the minimal nonsolvable $\mathcal{SM}_3$-groups.
\end{abstract}



\section{Introduction}

Throughout this paper, all groups are finite. The structure of a finite group is strongly constrained by the properties of its maximal subgroups. For example, a finite group $G$ is nilpotent if and only if every maximal subgroup of $G$ is normal in $G$. In the case of supersolvable groups, a classical theorem of Huppert states that a finite group $G$ is supersolvable if and only if every maximal subgroup of $G$ has prime index in $G$. In 1903, Miller and Moreno \cite{MIL} classified the finite non-abelian groups whose maximal subgroups are all abelian; these are the minimal non-abelian groups. In 1924, Schmidt \cite{SCH} described the finite non-nilpotent groups whose maximal subgroups are all nilpotent, namely the minimal non-nilpotent groups. Thompson \cite{THO} proved that if $G$ has a nilpotent maximal subgroup of odd order, then $G$ is solvable. Rose \cite{ROS1} classified the non-abelian simple groups possessing a nilpotent maximal subgroup of even order, and in \cite{ROS2} he showed that $G$ is solvable whenever every non-nilpotent maximal subgroup of $G$ is normal. Doerk \cite{DOE} studied finite nonsupersolvable groups whose maximal subgroups are all supersolvable (the minimal nonsupersolvable groups), while It\^{o} \cite{HUP} studied finite non-$p$-nilpotent groups whose maximal subgroups are all $p$-nilpotent (the minimal non-$p$-nilpotent groups). Moret\'{o} \cite{MOR} considered finite groups $G$ in which every maximal subgroup whose order is divisible by all prime divisors of $|G|$ is supersolvable. Shao and Beltr\'{a}n \cite{SHAO} described the structure of finite groups whose maximal subgroups are either $2$-nilpotent or normal. Beltr\'{a}n and Shao \cite{BELT1} determined the structure of groups whose maximal subgroups of order divisible by $3$ are all supersolvable. More recently, Beltr\'{a}n and Viudez \cite{BELT2} investigated arithmetic and structural properties of finite groups whose proper subgroups of order divisible by $p$ are supersolvable.

A natural next step is to impose such structural restrictions on second maximal subgroups. Recall that a second maximal subgroup of a group $G$ is a maximal subgroup of some maximal subgroup of $G$. It is well known that a finite group $G$ is supersolvable if all of its second maximal subgroups are normal in $G$. Suzuki \cite{SUZ} and Janko \cite{JAN} described the finite nonsolvable groups with this property; there are only two of them, namely $A_5$ and the special linear group $\operatorname{SL}(2,5)$. Belonogov \cite{BEL} described the finite solvable groups all of whose second maximal subgroups are nilpotent. Devivo \cite{DEV} studied finite groups whose second maximal subgroups all possess the Sylow tower property. Li \cite{LI1,LI2,LI3} investigated finite groups whose second maximal subgroups are all $2$-closed (respectively, $2'$-closed or $3$-closed). Later, Li \cite{LI4} studied nonsolvable groups in which every second maximal $3d$-subgroup is supersolvable. Meng, Chen and Lu \cite{MENG1} gave a complete classification of finite groups whose second maximal subgroups are all abelian. Deng, Meng and Lu \cite{DENG} classified finite groups whose second maximal subgroups of even order are all nilpotent. Meng and Lu \cite{MENG2} described finite solvable groups whose second maximal subgroups of even order are all supersolvable, and also determined the finite non-solvable groups with this property. There is also a substantial literature on the structure of finite groups obtained through the core relation between certain second maximal subgroups and the corresponding maximal subgroups (see \cite{MENGH1,MENGH2,MIAO,WANG,ZHOU}).\\

Motivated by these investigations, the present paper focuses on a distinct property of second maximal subgroups, namely $p$-nilpotency. More precisely, we study finite groups that are not $p$-nilpotent, while all of whose second maximal subgroups are $p$-nilpotent, where $p\in\pi(G)$ is a fixed prime. We call such groups $\mathcal{SM}_p$-groups. Recall that a group is $p$-nilpotent provided it possesses a normal Hall $p'$-subgroup. Thus, while the results surveyed above concern normality, nilpotency, closedness, or supersolvability of second maximal subgroups, our aim here is to understand how the $p$-nilpotency condition on all second maximal subgroups constrains the structure of a finite group.\\

For convenience, we introduce the following definition.

\begin{definition}
Let $G$ be a finite group and $p\in\pi(G)$. We call $G$ an $\mathcal{SM}_p$-group if $G$ is not $p$-nilpotent, but every second maximal subgroup of $G$ is $p$-nilpotent.
\end{definition}

Of course, every minimal non-$p$-nilpotent group is an $\mathcal{SM}_p$-group. Therefore, the class of $\mathcal{SM}_p$-groups may be regarded as a generalization of minimal non-$p$-nilpotent groups. By It\^{o}'s results, all minimal non-$p$-nilpotent groups are solvable. However, $\mathcal{SM}_p$-groups need not be solvable. For example, $A_5$ is an $\mathcal{SM}_p$-group for every $p\in\pi(A_5)$; $\operatorname{PSL}(2,7)$ is an $\mathcal{SM}_7$-group, but $\operatorname{PSL}(2,7)$ is not an $\mathcal{SM}_p$-group for $p=2,3$. The group $\operatorname{PSL}(2,8)$ is an $\mathcal{SM}_p$-group for $p=2,7$, but it is not an $\mathcal{SM}_3$-group.\\

Our first objective is to characterize the structure of solvable $\mathcal{SM}_p$-groups. The main results are stated below.

\begin{theorem}
Let $G$ be a solvable finite group and $p\in\pi(G)$. If $G$ is an $\mathcal{SM}_p$-group, then the following statements hold.

(1) $\pi(G)=\{p,q\}$, and $G$ satisfies one of the following:

~~(1.1) $G$ is minimal non-$p$-nilpotent;

 ~~(1.2) $G=P\rtimes Q$, where $P\in \operatorname{Syl}_p(G)$ and $Q\in \operatorname{Syl}_q(G)$. Furthermore, either $Q$ is cyclic, or $Q$ is isomorphic to one of $\mathbb{Z}_{q^n}\times\mathbb{Z}_q$, $M(q^n)$, and $Q_8$. In the latter case, $Q$ has a unique maximal subgroup that is normal in $G$;

~~(1.3) $O_{p,p'}(G)$ is minimal non-$p$-nilpotent and $|G:O_{p,p'}(G)|=p$;
~~(1.4) $G/O_q(G)$ is minimal non-$p$-nilpotent.

(2)  $\pi(G)=\{p,q,r\}$, and $G$ satisfies one of the following:

~(2.1) $G=R\rtimes H$, where $R$ is an elementary abelian $r$-group, $H=P\rtimes Q$ is a minimal non-$p$-nilpotent group, and $H$ acts irreducibly on $R$ by conjugation;

~~(2.2) $G=P\rtimes L$, where $P$ is either an elementary abelian group or a special $p$-group, and $L$ is a cyclic group of order $qr$.
\end{theorem}

Although we obtain a complete structural description for solvable $\mathcal{SM}_p$-groups, the analysis of non-solvable $\mathcal{SM}_p$-groups is substantially more complicated. We begin our investigation of the non-solvable case by establishing a fundamental necessary condition.  Recall that a group is $p$-closed if its Sylow $p$-subgroup is normal.

\begin{theorem}
Let $G$ be a non-solvable $\mathcal{SM}_p$-group and $P\in \operatorname{Syl}_p(G)$ for some $p\in\pi(G)$. Then $G$ is not $p$-closed.
\end{theorem}

A complete classification of non-solvable $\mathcal{SM}_p$-groups valid for an arbitrary prime $p\in\pi(G)$ seems intractable. As the earlier examples demonstrate, the $\mathcal{SM}_p$-property is highly sensitive to the prime $p$ under consideration. Li classified all non-solvable $\mathcal{SM}_2$-groups in \cite{LI2}. Motivated by this result, we focus on the case $p=3$ in the remainder of the paper. Our next goal is to classify all minimal non-solvable $\mathcal{SM}_3$-groups.

\begin{theorem}
Let $G$ be a minimal non-solvable group. If $G$ is an $\mathcal{SM}_3$-group, then either $G/Z(G)\cong \operatorname{PSL}(2,5)$, or $G\cong\operatorname{PSL}(2,3^p)$, where $p$ is an odd prime.
\end{theorem}

All unexplained notations and terminologies
    are standard and can be found in \cite {HUP,GOR,ROB}. In addition, $\pi(G)$ denotes the set of primes dividing
the order of $G$; $\mathbb{Z}_m$ denotes the cyclic group of order $m$; $C_{p}^d$  denotes the elementary abelian $p$-group
of order $p^d$; $A \times B$ means the direct product of $A $ and $B$. $ A \rtimes B$ means a split extension of the normal
subgroup $A$ by the non-normal subgroup $B$.

\section{Preliminaries}

In this section, we collect several auxiliary results that will be used throughout the proofs of our main theorems.

\begin{lemma} \cite{ROB}
Assume that every maximal subgroup of a finite group $G$ is nilpotent while $G$ itself is non-nilpotent (that is, $G$ is a minimal non-nilpotent group). Then

(1) $G$ is solvable;
(2)  $|G|=p^a q^b$, where $p$ and $q$ are distinct primes;
(3) $G$ possesses a unique Sylow $p$-subgroup $P$, and any Sylow $q$-subgroup $Q$ is cyclic. Hence $G=PQ$ and $P\trianglelefteq G$.
\end{lemma}

\begin{lemma} \cite{ROB}
Let $G$ be a finite group that is not $p$-nilpotent, but all of whose maximal subgroups are $p$-nilpotent (i.e., $G$ is a minimal non-$p$-nilpotent group). Then $G$ has a normal Sylow $p$-subgroup $P$ such that $|G:P|$ is a power of a prime $q\neq p$. Moreover, every maximal subgroup of $G$ is nilpotent.
\end{lemma}

\begin{lemma} \cite{DENG}
Let $G=PQ$ be a minimal non-$p$-nilpotent group, where $P\in \operatorname{Syl}_p(G)$ and $Q\in \operatorname{Syl}_q(G)$. Then

(1) $C_P(Q)=P'$, and $C_{P/P'}(Q)=1$;

(2) if $K$ is a nontrivial normal subgroup of $G$, then either $P$ is a maximal subgroup of $K$, or $K\leq Z(G)$.
\end{lemma}

\begin{lemma} \cite{DENG}
Let $G$ be a finite group and $M$ a maximal subgroup of $G$. Suppose that $G$ is not $q$-nilpotent and $M=PQ$ is a minimal non-$p$-nilpotent group, where $P\in \operatorname{Syl}_p(M)$ and $Q\in \operatorname{Syl}_q(G)$. Then

 (1) every proper subgroup of $Q$ is normal in $G$;

 (2)  if $M$ is not normal in $G$, then every proper subgroup of $Q$ is contained in $Z(G)$.
\end{lemma}

\begin{lemma} \cite{HUP}
Let $G$ be a finite solvable group, and let $F(G)$ denote the Fitting subgroup of $G$. Then $C_G(F(G))\leq F(G)$.
\end{lemma}

\begin{lemma} \cite{GLA}
The finite nonabelian simple groups that do not contain $S_4$ as a subgroup are precisely the following:

(1) $\operatorname{Sz}(q)$, $\operatorname{PSL}(2,q)$, $\operatorname{PSU}(3,q)$, where $q=2^n$ and $n\geq 2$;

(2) $J_1$ and the Ree groups;

(3) $\operatorname{PSL}(2,p)$, where $p\equiv 3$ or $5 \pmod{8}$.
\end{lemma}

\begin{lemma} \cite{ROB}
A finite noncyclic $q$-group with a cyclic maximal subgroup is isomorphic to one of the following groups:

(1) the abelian group $\mathbb{Z}_{q^{n-1}}\times \mathbb{Z}_q$ $(n\geq 2)$;

(2) the modular $q$-group $M(q^n)=\langle a,b\mid a^{q^{n-1}}=b^q=1,\ a^b=a^{1+q^{n-2}}\rangle$ $(n\geq 3)$;

(3)  the dihedral group $D_{2^n}=\langle a,b\mid a^{2^{n-1}}=b^2=1,\ a^b=a^{-1}\rangle$ $(n\geq 3)$;

(4) the semidihedral group $SD_{2^n}=\langle a,b\mid a^{2^{n-1}}=b^2=1,\ a^b=a^{-1+2^{n-2}}\rangle$ $(n\geq 4)$;

(5) the generalized quaternion group $Q_{2^n}=\langle a,b\mid a^{2^{n-1}}=1,\ a^{2^{n-2}}=b^2,\ a^b=a^{-1}\rangle$ $(n\geq 3)$.
\end{lemma}

\begin{lemma} \cite{ROB}
If $G$ has a nilpotent maximal subgroup of odd order, then $G$ is solvable.
\end{lemma}

Recall that a minimal simple group is a non-abelian simple group all of whose proper subgroups are solvable. By \cite {BELT1}, every nonabelian simple group contains a minimal simple subgroup.

\begin{lemma} \cite{BELT1}
If $G$ is a finite nonabelian simple group and $G\not\cong \operatorname{Sz}(q)$, then $G$ contains a minimal simple subgroup which is not isomorphic to $\operatorname{Sz}(2^p)$ for any odd prime $p$.
\end{lemma}

Thompson \cite{THO2} classified all minimal simple groups.

\begin{lemma} \cite{THO2}
Let $G$ be a minimal simple group. Then $G$ is isomorphic to one of the following:

(1) $\operatorname{PSL}(3,3)$;

(2) the Suzuki group $\operatorname{Sz}(2^f)$, where $f$ is an odd prime;

(3) $\operatorname{PSL}(2,p)$, where $p$ is a prime with $p>3$ and $5\nmid p^2-1$;

(4) $\operatorname{PSL}(2,2^f)$, where $f$ is a prime;

(5) $\operatorname{PSL}(2,3^f)$, where $f$ is an odd prime.
\end{lemma}

\section{Proof of Theorem 1.2}

This section is devoted to the proof of Theorem 1.2. We first establish the following result.
\begin{theorem}
Let $G$ be a solvable $\mathcal{SM}_p$-group. Then $|\pi(G)|=2$ or $3$.
\end{theorem}

{\noindent\bf Proof.}
Since $G$ is an $\mathcal{SM}_p$-group, every second maximal subgroup of $G$ is $p$-nilpotent. Let $M$ be an arbitrary maximal subgroup of $G$. Then every maximal subgroup of $M$ is a second maximal subgroup of $G$, and is therefore $p$-nilpotent. Hence $M$ is either $p$-nilpotent or minimal non-$p$-nilpotent.

If all maximal subgroups of $G$ are $p$-nilpotent, then, as $G$ itself is not $p$-nilpotent, $G$ is a minimal non-$p$-nilpotent group. By Lemma 2.2, $|\pi(G)|=2$, and the assertion holds.

Now assume that $G$ has a maximal subgroup $M$ which is minimal non-$p$-nilpotent. By Lemma 2.2 again, $|\pi(M)|=2$. Write $\pi(M)=\{p,q\}$. Since $G$ is solvable and $M$ is maximal in $G$, $|G:M|$ is a prime power for some prime $r\in\pi(G)$. If $r\in\pi(M)$, then $|\pi(G)|=|\pi(M)|=2$. If $r\notin\pi(M)$, then $\pi(G)=\pi(M)\cup\{r\}=\{p,q,r\}$, so $|\pi(G)|=3$. This completes the proof. $\Box$\\

The preceding theorem shows that a solvable $\mathcal{SM}_p$-group has exactly two or three distinct prime divisors. We now restrict our attention to the two-prime case $\pi(G)=\{p,q\}$ and classify the groups in this setting.

\begin{theorem}
Let $G$ be a finite group with $\pi(G)=\{p,q\}$. If $G$ is an $\mathcal{SM}_p$-group, then $G$ satisfies one of the following:

(1) $G$ is a minimal non-$p$-nilpotent group;

(2) $G=P\rtimes Q$, where $P\in \operatorname{Syl}_p(G)$ and $Q\in \operatorname{Syl}_q(G)$. Furthermore, either $Q$ is cyclic, or $Q$ is isomorphic to one of $\mathbb{Z}_{q^n}\times\mathbb{Z}_q$, $M(q^n)$, and $Q_8$. In the latter case, $Q$ has a unique maximal subgroup that is normal in $G$;

(3) $O_{p,p'}(G)$ is a minimal non-$p$-nilpotent group and $|G:O_{p,p'}(G)|=p$;

(4) $G/O_q(G)$ is a minimal non-$p$-nilpotent group.
\end{theorem}

{\noindent\bf Proof.}
By hypothesis, we may write $G=PQ$ for an $\mathcal{SM}_p$-group $G$, where $P\in \operatorname{Syl}_p(G)$ and $Q\in \operatorname{Syl}_q(G)$. Since $G$ is not $p$-nilpotent, $Q$ is not normal in $G$.

If all maximal subgroups of $G$ are $p$-nilpotent, then $G$ is a minimal non-$p$-nilpotent group. Thus assertion (1) holds. We may therefore assume that $G$ contains a maximal subgroup $H$ which is not $p$-nilpotent. By the definition of an $\mathcal{SM}_p$-group, $H$ is minimal non-$p$-nilpotent and hence also minimal non-nilpotent. The proof is divided into the following two cases.\\

Case I: $G$ is $p$-closed.

If $Q$ is cyclic, then the first part of assertion (2) holds. We may henceforth assume that $Q$ is noncyclic. Then $Q\not\leq H$ by Lemma 2.1. Since $H$ is maximal in $G$, $|G:H|$ is a prime power. As $P\trianglelefteq G$, we write
\begin{center}
$H=P\rtimes Q_0,\quad \text{where } Q_0<Q$.
\end{center}
Applying Lemma 2.1 again, $Q_0$ is cyclic. Moreover, the maximality of $H$ implies that $Q_0$ is a maximal subgroup of $Q$. Thus $Q$ admits a cyclic maximal subgroup. By Lemma 2.7, a finite noncyclic $q$-group with a cyclic maximal subgroup is fully classified and is isomorphic to one of the following: the abelian group $\mathbb{Z}_{q^{n-1}}\times\mathbb{Z}_q$, the modular $q$-group $M(q^n)=\mathbb{Z}_{q^{n-1}}\rtimes\mathbb{Z}_q$, the dihedral group $D_{2^n}$ $(n\geq3)$, the semidihedral group $SD_{2^n}$ $(n\geq4)$, and the generalized quaternion group $Q_{2^n}$ $(n\geq3)$.

We now claim that $Q$ has at most one noncyclic maximal subgroup. Suppose, for contradiction, that $Q_1$ and $Q_2$ are two distinct noncyclic maximal subgroups of $Q$. Then each $PQ_i$ is a normal maximal subgroup of $G$ for $i=1,2$. By Lemmas 2.1 and 2.2, $PQ_i$ cannot be minimal non-$p$-nilpotent. By hypothesis, $PQ_i$ is $p$-nilpotent, so $PQ_i=P\times Q_i$ is nilpotent for $i=1,2$. In particular, $Q_i\trianglelefteq G$. It follows that $Q=\langle Q_1,Q_2\rangle\trianglelefteq G$, which forces $G$ to be $p$-nilpotent, contradicting the fact that $G$ is not $p$-nilpotent. Therefore $Q$ has at most one noncyclic maximal subgroup.

One may verify that the dihedral group $D_{2^n}$ $(n\geq3)$, the semidihedral group $SD_{2^n}$ $(n\geq4)$, and the generalized quaternion group $Q_{2^n}$ $(n\geq4)$ all possess two noncyclic maximal subgroups. Hence $Q$ cannot be isomorphic to these groups. Consequently, $Q\cong \mathbb{Z}_{q^{n-1}}\times\mathbb{Z}_q$, $M(q^n)$, or $Q_8$.

It remains to show that, whenever every maximal subgroup of $Q$ is cyclic, there exists a maximal subgroup $Q_1$ of $Q$ such that $PQ_1$ is nilpotent and so $Q_1\trianglelefteq G$.

Suppose, to the contrary, that $PQ_1$ is nonnilpotent for every maximal subgroup $Q_1$ of $Q$. By hypothesis, $PQ_1=P\rtimes Q_1$ is minimal non-$p$-nilpotent. Now $Q$ is a minimal noncyclic group, so $Q\cong \mathbb{Z}_q\times\mathbb{Z}_q$ or $Q\cong Q_8$.

First, suppose $Q\cong \mathbb{Z}_q\times\mathbb{Z}_q$. Consider the quotient $\overline{G}=G/P'$. For any $a\in Q\setminus\{1\}$, $\langle a\rangle$ is a maximal subgroup of $Q$, and thus $P\langle a\rangle=P\rtimes\langle a\rangle$ is minimal non-$p$-nilpotent. Then $\overline{P\langle a\rangle}$ is also minimal non-$p$-nilpotent. By the Hall-Higman theorem, $C_{\overline{P}}(\overline{a})=1$. Thus $\overline{G}$ is a Frobenius group with Frobenius complement $\overline{Q}$. This forces $\overline{Q}$ to be cyclic, and hence $Q$ is cyclic because $Q\cong\overline{Q}$, a contradiction.

Second, suppose $Q\cong Q_8$. Then $PZ(Q)$ is a normal second maximal subgroup of $G$ and is therefore nilpotent. This yields $Z(Q)\trianglelefteq G$. Consider the quotient $\overline{G}=G/P'Z(G)$. Then $\overline{Q}\cong\mathbb{Z}_2\times\mathbb{Z}_2$. For any $a\in Q\setminus Z(Q)$, $\langle a\rangle$ is a maximal subgroup of $Q$, so $P\langle a\rangle$ is a normal maximal subgroup of $G$. By the preceding argument, $P\langle a\rangle=P\rtimes\langle a\rangle$ is minimal non-$p$-nilpotent, and hence $\overline{P\langle a\rangle}$ is minimal non-$p$-nilpotent. By the Hall-Higman theorem, $C_{\overline{P}}(\overline{a})=1$. Therefore $\overline{G}$ is a Frobenius group with Frobenius complement $\overline{Q}$, which implies that $\overline{Q}$ is cyclic, a contradiction.

Combining the above arguments, assertion (2) holds.\\

Case II: $G$ is not $p$-closed.

Since $H$ is a maximal subgroup of $G$, $|G:H|$ is a prime power. We distinguish two subcases according to whether $|G:H|$ is a power of $p$ or a power of $q$.

Subcase i: $|G:H|=p^a$.

In this subcase, we may assume $Q\leq H$. Since $H$ is minimal non-$p$-nilpotent, Lemma 2.1 implies that $Q$ is cyclic.

We claim that $G$ has a normal maximal subgroup $K$ with $|G:K|=p$. If $H\trianglelefteq G$, we may take $K=H$, and then $|G:K|=p$, so the claim holds. Suppose $H$ is not normal in $G$. By Lemma 2.4, every proper subgroup of $Q$ is contained in $Z(G)$. As $G$ is solvable, $G$ admits a normal maximal subgroup $K$. If $|G:K|=q$, then $Q\cap K\in \operatorname{Syl}_q(K)$ is a proper subgroup of $Q$, whence $Q\cap K\leq Z(G)$. It follows that the Sylow $p$-subgroup of $K$ is normal in $G$. But this Sylow $p$-subgroup of $K$ is also a Sylow $p$-subgroup of $G$, so $P\trianglelefteq G$, a contradiction. Therefore $|G:K|=p$, and the claim is established. Consequently, $K=O_{p,p'}(G)$ is a minimal non-$p$-nilpotent group, and assertion (3) follows.

Subcase ii: $|G:H|=q^b$.

In this subcase, we may assume $P\leq H$. Since $P$ is not normal in $G$, $O_p(G)<P$. If $O_q(G)\leq H$, then
\begin{center}
$F(G)=O_p(G)\times O_q(G)\leq H$.
\end{center}
It follows that $P$ is not a maximal subgroup of $F(G)$. By Lemma 2.3(2), $F(G)\leq Z(H)$, so $F(G)<H\leq C_G(F(G))$. However, Lemma 2.5 gives $C_G(F(G))\leq F(G)$. This is a contradiction. Hence $O_q(G)\not\leq H$, and so $G=HO_q(G)$. Since $H$ is minimal non-$p$-nilpotent, $P\trianglelefteq H$. This implies that $H$ cannot be normal in $G$; otherwise $P\trianglelefteq G$, a contradiction. Applying Lemma 2.4(2), every maximal subgroup $Q_0$ of the Sylow $q$-subgroup of $H$ lies in $Z(H)$, so $Q_0=O_q(H)=O_q(Z(H))$. Let $Q_1\leq O_q(G)$ be a minimal normal subgroup of $G$ such that $Q_0<Q_1$. Then $Q_1\not\leq H$, which gives $G=HQ_1$ and $H\cap Q_1=Q_0$. Furthermore,
\begin{center}
$G/Q_1=HQ_1/Q_1\cong H/(H\cap Q_1)=H/Q_0$.
\end{center}
Thus $G/Q_1$ is a minimal non-$p$-nilpotent group of order $p^m q$. This forces $O_q(G)=Q_1$, and assertion (4) is obtained. This completes the proof. $\Box$\\

The preceding theorem completes the classification for the case $|\pi(G)|=2$. We now treat the remaining case $\pi(G)=\{p,q,r\}$ in the next theorem.

\begin{theorem}
Let $G$ be a solvable group with $\pi(G)=\{p,q,r\}$. If $G$ is an $\mathcal{SM}_p$-group, then $G$ satisfies one of the following:

(1) $G=R\rtimes H$, where $R$ is an elementary abelian $r$-group, $H=P\rtimes Q$ is a minimal non-$p$-nilpotent group, and $H$ acts irreducibly on $R$ by conjugation;

(2) $G=P\rtimes L$, where $P$ is either an elementary abelian group or a special $p$-group, and $L$ is a cyclic group of order $qr$.
\end{theorem}

{\noindent\bf Proof.}
Suppose that $G$ is a solvable $\mathcal{SM}_p$-group with $\pi(G)=\{p,q,r\}$. Then $G$ has a Sylow system $\{P,Q,R\}$ such that $PQ$, $QR$, and $PR$ are subgroups of $G$, where $P\in \operatorname{Syl}_p(G)$, $Q\in \operatorname{Syl}_q(G)$, and $R\in \operatorname{Syl}_r(G)$. By the definition of an $\mathcal{SM}_p$-group, $G$ is not $p$-nilpotent, so $G$ contains a minimal non-$p$-nilpotent subgroup $H$. By Lemma 2.2, $|\pi(H)|=2$. Since $|\pi(G)|=3$, $H$ is a proper subgroup of $G$. By hypothesis, $H$ is maximal in $G$, so $|G:H|$ is a prime power. Without loss of generality, we take $H=PQ$. By Lemma 2.1, $H=P\rtimes Q$ and $Q$ is cyclic.

Suppose first that $R\trianglelefteq G$. Since $H$ is maximal in $G$, $H$ acts irreducibly on $R$ by conjugation. Hence $R$ is an elementary abelian $r$-group, and assertion (1) holds.

Now suppose $R$ is not normal in $G$. Then $O_r(G)\neq R$. Since $H$ is maximal in $G$, $O_r(G)=1$, and so
\begin{center}
$F(G)=O_p(G)\times O_q(G)<H$.
\end{center}
We claim that $P\trianglelefteq G$. Suppose, for contradiction, that $P$ is not normal in $G$. Then $O_p(G)<P$. By Lemma 2.3(2), $F(G)\leq Z(H)$. It follows that $F(G)<H\leq C_G(F(G))$, contradicting $C_G(F(G))\leq F(G)$. This proves the claim.

Let $K=PR$. We claim that $K$ is also minimal non-$p$-nilpotent. If not, then $K$ is $p$-nilpotent. As $P\trianglelefteq G$, $K=P\times R$ is nilpotent. Since $O_r(G)=1$, $K$ is not normal in $G$. Recall that $H=P\rtimes Q$ is minimal non-$p$-nilpotent; by Lemma 2.4(1), every proper subgroup of $Q$ is normal in $G$. Thus $O_q(G)$ is a maximal subgroup of $Q$. Consider the quotient $\overline{G}=G/O_q(G)$. Then $O_q(\overline{G})=1$ and $O_r(\overline{G})=1$, so $F(\overline{G})=O_p(\overline{G})=\overline{P}$. This implies $C_{\overline{G}}(\overline{P})\leq \overline{P}$. On the other hand, $\overline{K}=\overline{P}\times\overline{R}$ is nilpotent, which yields $\overline{R}\leq C_{\overline{G}}(\overline{P})$, a contradiction. Therefore $K=P\rtimes R$ is minimal non-$p$-nilpotent, and consequently $R$ is cyclic. Applying Lemma 2.4(1) again, every proper subgroup of $R$ is normal in $G$. By the maximality of $H$, $|R|=r$. Similarly, every proper subgroup of $Q$ is normal in $G$, so $|Q|=q$ by maximality of $H_1$. Without loss of generality, assume $q<r$. Then $R\trianglelefteq QR$, and hence $K=P\rtimes R\trianglelefteq G$.

Finally, we claim that $QR$ is cyclic. Suppose that $QR$ is noncyclic. Then $QR=Q\rtimes R$ and $C_R(Q)=1$.

First assume $P$ is abelian. If $C_P(Q)\neq 1$, then $C_P(Q)Q$ and $[P,Q]Q$ are proper subgroups of $H$ and are therefore nilpotent. This gives $H=([P,Q]\times C_P(Q))\rtimes Q$, which is nilpotent, a contradiction. Hence $C_P(Q)=1$, and so $C_K(Q)=1$. Since $K\trianglelefteq G$, $G$ is a Frobenius group with Frobenius kernel $K$. This forces $K$ to be nilpotent and hence cyclic, a contradiction.

Now assume $P$ is nonabelian. Since $P\trianglelefteq G$, $P'\trianglelefteq G$. Consider the quotient $\overline{G}=G/P'$. Then $P/P'$ is abelian. Repeating the preceding argument, $\overline{QR}$ is cyclic, which implies that $QR$ itself is cyclic. This is another contradiction. The claim follows. This completes the proof. $\Box$\\

{\noindent\bf Proof of Theorem 1.2.}
The conclusion of Theorem 1.2 follows immediately from Theorems 3.1, 3.2, and 3.3. $\Box$

\section{Proof of Theorem 1.3}

{\noindent\bf Proof of Theorem 1.3.}
Suppose, for contradiction, that the conclusion fails. Let $P\in \operatorname{Syl}_p(G)$. Then $P\trianglelefteq G$. By Zassenhaus's theorem, $G$ admits a $p'$-Hall subgroup $M$ such that $G=P\rtimes M$. Since $G$ is non-solvable, $M$ is non-solvable. For every Sylow subgroup $Q$ of $M$, $PQ$ is a proper subgroup of $G$. As $G$ is an $\mathcal{SM}_p$-group, every subgroup of $G$ is either $p$-nilpotent or minimal non-$p$-nilpotent. If each $PQ$ is $p$-nilpotent, then $PQ=P\times Q$ is nilpotent. It follows that $G=P\times M$ is $p$-nilpotent, which is a contradiction. Hence there exists a Sylow $q$-subgroup $Q$ of $M$ such that $PQ$ is minimal non-$p$-nilpotent. By hypothesis, $PQ$ is a maximal subgroup of $G$, so $Q$ is maximal in $M$. By Lemma 2.8, $Q\in \operatorname{Syl}_2(M)$. On the other hand, since $P\rtimes Q$ is minimal non-$p$-nilpotent, Lemma 2.1 implies that $Q$ is cyclic. Applying Burnside's theorem, $G$ is $2$-nilpotent and therefore solvable, a contradiction. Consequently, $G$ is not $p$-closed. This completes the proof. $\Box$

 \section{Proof of Theorem 1.4}

In this section, we work toward the proof of Theorem 1.4.

\begin{theorem}
Let $G$ be a non-abelian simple group.  Suppose that   every second maximal subgroup of $G$ is $3$-nilpotent. Then $G$ is one of the following groups.

(1)  $\operatorname{Sz}(2^{2n+1})$;

(2)  $\operatorname{PSL}(2,5)$;

(3) $\operatorname{PSL(2,3^p)}$, where $p$ is an odd prime.
\end{theorem}
 {\noindent\bf  Proof.} Let $G$ be a non-abelian simple group such that all second maximal subgroups of $G$ are $3$-nilpotent. Then  every proper subgroup of $G$ is either $3$-nilpotent or minimal non-$3$-nilpotent. Since the Suzuki simple groups $\operatorname{Sz}(2^k)$ are the only non-abelian simple groups of $3'$-order, the case $G\cong \operatorname{Sz}(2^{2n+1})$ trivially satisfies the hypothesis.

Assume  that $G\not\cong \operatorname{Sz}(2^k)$. By Lemma 2.9, $G$ contains a minimal simple subgroup not isomorphic to $\operatorname{Sz}(2^q)$ for any odd prime $q$. If $G$ is not minimal simple, then $G$ admits a proper subgroup $H$ with $3\mid |H|$ such that $H$ is minimal simple. Such an $H$ is neither $3$-nilpotent nor minimal non-$3$-nilpotent, which yields a contradiction. Consequently, $G$ must be a minimal simple group. By Lemma 2.10, $G$ is isomorphic to one of
\begin{center}
$\operatorname{PSL}(3,3),\quad \operatorname{PSL}(2,p),\quad \operatorname{PSL}(2,2^f),\quad \operatorname{PSL}(2,3^f)$,
\end{center}
where $p>3$ is an odd prime with $5\nmid p^2-1$, $f$ is prime in the second case, and $f$ is an odd prime in the last case.

We next observe that $S_4$ is neither $3$-nilpotent nor minimal non-$3$-nilpotent. Therefore, $S_4$ cannot be embedded as a subgroup of $G$. Applying Lemma 2.6, $\operatorname{PSL}(3,3)$ is excluded, since it possesses a maximal subgroup isomorphic to $S_4$.

Suppose $G\cong \operatorname{PSL}(2,p)$ for an odd prime $p>3$ satisfying $5\nmid p^2-1$. Then $G$ has maximal subgroups $M_1\cong D_{p+1}$ and $M_2\cong D_{p-1}$. As $p>3$, $3$ divides either $p-1$ or $p+1$. If $3\mid p-1$, then $M_2\cong D_{p-1}$ is $3$-closed and hence not $3$-nilpotent. By the hypothesis, $M_2$ must be minimal non-$3$-nilpotent. This forces $p-1=6$, so $p=7$. But $\operatorname{PSL}(2,7)$ contains a subgroup isomorphic to $S_4$ by Lemma 2.6, which is impossible. Thus $3\mid p+1$. A parallel argument gives $p+1=6$, whence $p=5$ and $G\cong \operatorname{PSL}(2,5)$.

Now let $G\cong \operatorname{PSL}(2,2^p)$ with $p$ prime. If $p>2$, then $p$ is odd and $3\mid 2^p+1$. The group $G$ has a maximal subgroup isomorphic to the dihedral group $D_{2(2^p+1)}$. This dihedral group is neither $3$-nilpotent nor minimal non-$3$-nilpotent, a contradiction. Hence $p=2$, and $G\cong \operatorname{PSL}(2,2^2)\cong \operatorname{PSL}(2,5)$.

Finally, consider $G\cong \operatorname{PSL}(2,3^p)$ where $p$ is an odd prime. This group has four conjugacy classes of maximal subgroups, isomorphic respectively to $D_{3^p+1}$, $D_{3^p-1}$, $A_4$, and $\mathbb{Z}_3^p\rtimes \mathbb{Z}_{(3^p-1)/2}$. One checks directly that $G$ satisfies the required condition. The proof is complete. $\Box$\\

 The definition of $\mathcal{SM}_3$-groups requires $3\in\pi(G)$, so the Suzuki groups are excluded from the list of the above theorem.

\begin{theorem}
Let $G$ be a non-abelian simple group. If $G$ is an $\mathcal{SM}_3$-group, then either $G\cong \operatorname{PSL}(2,5)$ or $G\cong \operatorname{PSL}(2,3^p)$, where $p$ is an odd prime.
\end{theorem}

 {\noindent\bf  Proof.} Suppose that $G$ is an $\mathcal{SM}_3$-group. Then $3\in\pi(G)$. Since $G$ is a non-abelian simple group, the conclusion follows from Theorem 5.1. $\Box$\\

 We now proceed to the proof of Theorem 1.4.\\

  {\noindent\bf  Proof of Theorem 1.4.} Since $G$ is a minimal non-solvable group, $G/\Phi(G)$ is a minimal simple group, and consequently $Z(G)\leq \Phi(G)$. We claim that $3\mid |G/\Phi(G)|$. Suppose, to the contrary, that $3\nmid |G/\Phi(G)|$. Let $T\in \operatorname{Syl}_3(\Phi(G))$. Then $T\in \operatorname{Syl}_3(G)$. Since $\Phi(G)$ is nilpotent, $T$ is characteristic in $\Phi(G)$ and hence normal in $G$. However, Theorem 1.3 implies that $G$ is not $3$-closed. This yields a contradiction, so the claim follows.

Further, by the definition of an $\mathcal{SM}_3$-group, one can verify that $G/\Phi(G)$ is also an $\mathcal{SM}_3$-group. Applying Theorem 5.2, we obtain $G/\Phi(G)\cong \operatorname{PSL}(2,5)$ or $G/\Phi(G)\cong \operatorname{PSL}(2,3^p)$, where $p$ is an odd prime.

In what follows, we prove that $\Phi(G)\leq Z(G)$.

Since $G$ is non-solvable and not $3$-nilpotent, $G$ admits a maximal subgroup $M$ which is minimal non-$3$-nilpotent. By Lemma 2.1, we may write
\begin{center}
$M=T\rtimes P$,
\end{center}
where $T\in \operatorname{Syl}_3(M)$, $P$ is cyclic, and $P\in \operatorname{Syl}_p(M)$ for some prime $p\in\pi(G)$.

Choose $T_1\in \operatorname{Syl}_3(G)$ such that $T=T_1\cap M$. We claim that $T=T_1$. Suppose that $T<T_1$. Then $|N_G(T):T|_3\geq 3$, which implies $M<N_G(T)\leq G$. By the maximality of $M$, we have $N_G(T)=G$; that is, $T\trianglelefteq G$. Consider the quotient $G/T$. Then $M/T\cong P$ is a maximal subgroup of $G/T$, so $P\in \operatorname{Syl}_p(G)$. If $p=2$, then Burnside's theorem implies that $G$ is $2$-nilpotent, which forces $G$ to be solvable, a contradiction. Therefore $p$ is an odd prime. Now $M/T$ is a nilpotent maximal subgroup of $G/T$ of odd order. By Lemma 2.8, $G/T$ is solvable, and hence $G$ is solvable. This is again a contradiction. Thus the claim holds.

We now have $T=T_1\in \operatorname{Syl}_3(G)$ and $M=N_G(T)=T:P$. Moreover, $\Phi(G)\leq M$. Let $T_0\in \operatorname{Syl}_3(\Phi(G))$. Then $T_0\trianglelefteq G$ and $T_0<T$. By Lemma 2.4(2), $\Phi(G)\leq Z(M)$. Hence, for every $g\in G$, we have $\Phi(G)\leq Z(M^g)$. In other words,
\begin{center}
$C_G(\Phi(G))\geq \langle M^g \mid g\in G\rangle = G$.
\end{center}
Therefore $\Phi(G)\leq Z(G)$. Combined with the earlier inclusion $Z(G)\leq \Phi(G)$, we conclude that $\Phi(G)=Z(G)$. This completes the proof. $\Box$ \\

 \noindent{\bf Declaration of Interest}

 The authors declared there don't exist potential competing interests.\\

 \noindent{\bf Availability of data and materials}

Data sharing not applicable to this article as no data sets were generated or
analysed during the current study. \\

\end{document}